\documentclass[11pt,a4paper]{amsart}
\usepackage[margin=27mm]{geometry}
\usepackage{amsmath,amssymb,amsthm,mathtools,mathrsfs}
\usepackage[all]{xy}
\usepackage[hidelinks]{hyperref}
\usepackage{cleveref}

\theoremstyle{plain}
\newtheorem{theorem}{Theorem}[section]
\newtheorem{corollary}[theorem]{Corollary}
\newtheorem{lemma}[theorem]{Lemma}
\newtheorem{proposition}[theorem]{Proposition}

\newtheorem{maintheorem}{Theorem}
\newenvironment{mainthm}[1]
{\renewcommand{\themaintheorem}{#1}
\begin{maintheorem}}
{\end{maintheorem}}

\newtheorem{maincorollary}{Corollary}
\newenvironment{maincor}[1]
{\renewcommand{\themaincorollary}{#1}
\begin{maincorollary}}
{\end{maincorollary}}

\crefalias{maintheorem}{theorem}
\crefalias{maincorollary}{corollary}

\theoremstyle{definition}
\newtheorem{remark}[theorem]{Remark}
\newtheorem{notation}[theorem]{Notation}

\DeclareMathOperator{\IM}{Im}
\DeclareMathOperator{\Sym}{Sym}
\DeclareMathOperator{\rank}{rank}
\DeclareMathOperator{\Ann}{Ann}
\DeclareMathOperator{\tr}{tr}
\DeclareMathOperator{\Sp}{Sp}
\DeclareMathOperator{\codim}{codim}
\DeclareMathOperator{\Sing}{Sing}
\DeclareMathOperator{\corank}{corank}

\newcommand{\C}{\mathbb C}

\newcommand{\cJ}{\mathcal{J}}
\newcommand{\cH}{\mathcal{H}}
\newcommand{\cM}{\mathcal{M}}

\newcommand{\cX}{\mathcal{X}}

\newcommand{\cS}{\mathcal{S}}

\def\cO{\mathcal{O}}
\def\cD{\mathcal{D}}

\def\cC{\mathcal{C}}
\def\cL{\mathcal{L}}

\def\mult{\mathrm{mult}}

\def\PGSp{\mathrm{PGSp}}
\def\scheme{\mathrm{scheme}}

\def\HH{\mathbb{H}}
\def\RR{\mathbb{R}}
\def\CC{\mathbb{C}}
\def\QQ{\mathbb{Q}}
\def\ZZ{\mathbb{Z}}
\def\rar{\rightarrow}
\def\lra{\longrightarrow}
\def\pa{\partial}
\def\cA{\mathcal{A}}
\def\cD{\mathcal{D}}
\def\cE{\mathcal{E}}

\def\Mov{\mathrm{Mov}}
\def\Eff{\mathrm{Eff}}
\def\hyp{\mathrm{hyp}}

\def\Sym{\mathrm{Sym}}
\def\PP{\mathbb{P}}
\def\Dg{\mathrm{Dg}}

\def\cW{\mathcal{W}}
\def\cK{\mathcal{K}}

\def\wti#1{\widetilde{#1}}
\def\ti#1{\tilde{#1}}
\def\reg{\mathrm{reg}}
\def\null{\mathrm{null}}
\def\Hess{\mathrm{Hess}(\theta)}

\begin{document}

\title{Conormal Gauss maps of subvarieties of $\cA_g$}

\author[S. Grushevsky]{Samuel Grushevsky}
\address{\noindent S. Grushevsky: Department of Mathematics and Simons Center for Geometry and Physics, Stony Brook University, Stony Brook, NY 11794-3651}
\email{samuel.grushevsky@stonybrook.edu}

\author[G. Mondello]{Gabriele Mondello}
\address{\noindent G. Mondello: Dipartimento di Matematica ``Guido Castelnuovo'', Sapienza Universit\`a di Roma, Piazzale Aldo Moro 5 -- 00185 Roma, Italy}
\email{mondello@mat.uniroma1.it}

\author[R. Salvati Manni]{Riccardo Salvati Manni}
\address{\noindent R. Salvati Manni}
\email{rsalvatimanni@gmail.com}
\date{}

\vspace{-1.5em}
\begin{abstract}
We prove that the Gauss map of every irreducible hypersurface in $\cA_g$ is non-degenerate for $g\geq3$. This gives an unconditional upper bound for the moving slope of $\cA_g$ in terms of its effective slope.

More generally, we show that any proper irreducible Hodge generic subvariety of $\cA_g$ for $g\geq2$ has a non-degenerate conormal Gauss map. This allows us to bound the dimensions of Hodge generic irreducible components of the Andreotti--Mayer loci, of the loci of principally polarized abelian varieties with a point of high multiplicity on the theta divisor, or with low rank of the Hessian at a singular point of the theta divisor. These results apply to every irreducible component of these loci whose codimension in $\cA_g$ is less than $g-1$, since such a component is automatically Hodge generic.
\end{abstract}
\maketitle

\section{Introduction and statements}
Let $g\geq2$, and let $\cA_g$ be the moduli space of principally polarized complex abelian varieties of dimension $g$. Its orbifold
uniformization $\pi:\HH_g\to\cA_g$ is given by the Siegel upper half-space
\[
\HH_g\coloneqq\{\tau=(\tau_{ij})\ \text{complex symmetric $g\times g$ matrix with $\mathrm{Im}(\tau)>0$}\}\subset\Sym^2\CC^g.
\]
We recall that $\HH_g$ is the unbounded realization of the Hermitian symmetric space $\Sp_{2g}(\RR)/\mathrm{U}_g$ and that $\cA_g$ is the quotient of $\HH_g$ by the arithmetic group $\Sp_{2g}(\ZZ)$.

For a subvariety $X\subset\cA_g$, we denote by $\wti{X}\coloneqq\pi^{-1}(X)$ its {\it{lift}} to $\HH_g$; we recall (see \cite{GMSMT}) that $X$ is called \emph{Hodge generic} if it is not contained in any proper special (Shimura) subvariety of $\cA_g$.

\subsection{Conormal Gauss map of Hodge generic subvarieties}
We use the trace pairing $\langle Q_1,Q_2\rangle\coloneqq\tr(Q_1\cdot Q_2)$ of matrices $Q_1,Q_2\in\Sym^2\CC^g$
to identify $\Sym^2\CC^g$ with its dual vector space.

Thinking of $\HH_g\subset\Sym^2\CC^g$, for a subvariety $X\subset\cA_g$ with smooth locus $\wti{X}_{\reg}$ of its lift, we view the projectivized conormal bundle $\PP(N^\vee_{\wti{X}_{\reg}/\HH_g})$ as a subset of $\wti{X}_{\reg}\times \PP(\Sym^2\CC^g)$, and denote by $\PP(N^\vee_{\wti{X}/\HH_g})$ its closure inside $\wti{X}\times \PP(\Sym^2\CC^g)$.

The conormal Gauss map is then defined as
\[
 \gamma_{\wti{X}/\HH_g}:
 \xymatrix@R=0in{
 \PP(N^\vee_{\wti{X}/\HH_g})\ar[rr] && \PP(\Sym^2\CC^g)\\
 (\tau,[Q])\ar@{|->}[rr] && [Q]
 }
\]
We call the map $\gamma_{\wti{X}/\HH_g}$ \emph{non-degenerate} if its differential is surjective at some point of 
$\PP(N^\vee_{\wti{X}_{\reg}/\HH_g})$.

Our first main result is the following.

\begin{mainthm}{A}[Non-degeneracy of the conormal Gauss map]\label{main-thm2}
Let $g\geq2$ and let $X\subsetneq\cA_g$ be an irreducible
Hodge generic subvariety. Then
$\gamma_{\wti{X}/\HH_g}$ is non-degenerate.
\end{mainthm}

Equivalently, a proper irreducible subvariety of $\cA_g$ whose lift to $\HH_g$ has degenerate conormal Gauss map is {\em not} Hodge generic.
The proof shows that general fibers of a degenerate conormal Gauss map
are locally open subsets of affine subspaces. In particular, a dense
subset of $\wti{X}$ is covered by affine lines in $\HH_g$.
By Ax--Lindemann, the Zariski closures of their images in $\cA_g$
are positive-dimensional weakly special subvarieties contained in $X$.
The non-density theorem of Ullmo \cite[Thm.~1.3]{U} then excludes
this behavior for a Hodge generic $X\subsetneq\cA_g$.

\subsection{The case of divisors and the moving slope}\label{sec:intro-divisors}
For a holomorphic function $F:\HH_g\rar\CC$, its {\em gradient matrix} is 
\[
\arraycolsep=5pt\def\arraystretch{1.5}
\pa F\coloneqq\left(
\begin{array}{cccc}
\frac{\pa F}{\pa\tau_{11}} & \frac{\pa F}{2\pa\tau_{12}} & \cdots & \frac{\pa F}{2\pa\tau_{1g}}\\
\frac{\pa F}{2\pa\tau_{21}} & \frac{\pa F}{\pa\tau_{22}} & \cdots &
\frac{\pa F}{2\pa\tau_{2g}}\\
\vdots & \vdots & \ddots & \vdots\\
\frac{\pa F}{2\pa\tau_{g1}} & \frac{\pa F}{2\pa\tau_{g2}} & \cdots &
\frac{\pa F}{\pa\tau_{gg}}
\end{array}
\right)
\]
so that $\det(\pa F):\HH_g\rar\CC$ is a holomorphic function, and $dF=\tr(\partial F\cdot d\tau)$.
A {\it{(scalar) Siegel modular form of weight $k$}} is a holomorphic function $F:\HH_g\rar\CC$ that satisfies
\[
 F(\gamma\cdot\tau)=\det(j(\gamma,\tau))^k \cdot F(\tau),
 \qquad \text{with}\quad j(\gamma,\tau)=C\tau+D,
\]
for $\gamma=\small{\begin{pmatrix}A&B\\C&D\end{pmatrix}}\in\Sp_{2g}(\ZZ)$. 
For $g=2$ we also allow a character $\chi:\Sp_4(\ZZ)\rar\{\pm 1\}$,
namely we consider functions $F$ that satisfy
$F(\gamma\cdot \tau)=\chi(\gamma)\cdot\det(j(\gamma,\tau))^k\cdot F(\tau)$.

For a reduced divisor $D\subset\cA_g$, its associated modular form $F$ is understood to define the reduced preimage $\wti{D}$ of $D$ in $\HH_g$:
it vanishes to order one along every analytically irreducible component. For $g\geq3$, the orbifold Picard group of $\cA_g$ is generated by the Hodge bundle, so such a divisor is defined by a scalar modular form. For $g=2$, we allow a character in order to retain a reduced equation upstairs. In particular, for the decomposable locus $\Sym^2\cA_1\subset\cA_2$ we use $\chi_5$ rather than $\chi_{10}=\chi_5^2$ as defining equation. The relation between irreducibility of divisors, their inverse images, and their associated modular forms is discussed in \cite{MSM}.

For hypersurfaces, the conormal Gauss map is the usual Gauss map.
Using the fact that all proper special subvarieties of $\cA_g$ have codimension at least $g-1$ (\Cref{prop:large})
and a separate calculation in the case $g=2$, \Cref{main-thm2} yields the
following result for every reduced divisor.

\begin{maincor}{A1}[Condition $(\star)$ holds]\label{main-thm}
Let $g\geq2$, let $D\subset\cA_g$ be a reduced divisor, and let
$F$ be its associated Siegel modular form (possibly with character
if $g=2$). Then, for every analytically irreducible component
$\wti{D}_i$ of $\wti{D}=\{F=0\}\subset\HH_g$,
\begin{equation*}\tag{$\star$}\label{eq:gradient-nonvanishing}
 \det(\partial F)|_{\wti{D}_i}\not\equiv0.
\end{equation*}
\end{maincor}

This provides the gradient non-vanishing condition used in
\cite[Cor.~B]{GIMS}. We refer to \cite{GIMS} for the definitions of effective and moving slope.

Let $F$ be any prime modular form (possibly with
character if $g=2$) of weight $a$ and boundary vanishing order $b>0$.
Since $F$ is then a cusp form, it is not singular, and so the weight
hypothesis $a\geq g/2$ in \cite{GIMS} is automatically satisfied.
By \Cref{main-thm}, the argument of \cite{GIMS} shows that the modular form
$\mathfrak D_{g,a}(F)$ constructed there is not divisible by $F$ and has
slope at most $\frac{a}{b}+\frac{2}{bg}$. Applying \cite[Lem.~2.2(i)]{GIMS} to
$F$ and to a prime factor of $\mathfrak D_{g,a}(F)$ of minimal slope, we
obtain
\[
 s_{\Mov}(\cA_g)\leq\frac ab+\frac{2}{bg}.
\]

Combining the above considerations with \cite[Lem.~2.2(iii)]{GIMS} gives:
\begin{maincor}{A2}[Upper bound on the moving slope of $\cA_g$]\label{cor:moving-general}
For $g\geq2$, suppose that the effective slope of $\cA_g$ is
realized by a unique modular form, up to taking powers and multiplying by nonzero constants.
Let $F$ be its reduced representative, with character allowed for $g=2$,
and let $a$ and $b>0$ be its weight and its boundary vanishing order,
respectively. Thus $s_{\Eff}(\cA_g)=a/b$. Then
\[
 \frac ab=s_{\Eff}(\cA_g)  \leq s_{\Mov}(\cA_g)\leq\frac ab+\frac{2}{bg}.
\]
Otherwise, $s_{\Eff}(\cA_g)=s_{\Mov}(\cA_g)$.
\end{maincor}

\begin{remark}
The form $\theta_{L,h,2}$ defined in \cite{DSMS} and used in \cite[Cor.~E]{GIMS} is prime.
An immediate consequence is the bound
\[
 s_{\Mov}(\cA_6)\leq\frac{43}{6},
\]
and the equality is, in fact, proven in \cite{HW}. 
\end{remark}

\begin{maincor}{A3}[Divisors and birational automorphisms]\label{cor:birational-automorphisms}
For every $g\geq 8$, every irreducible divisor in $\cA_g$ is of general type.
For $g=6$ and for every $g\geq 8$, one has
\[
 \operatorname{Bir}_{\C}(\cA_g)=\{\operatorname{Id}\}.
\]
\end{maincor}

\begin{proof}
Weissauer's argument \cite[Lemmas~1 and~3, \S\S3--4]{We} shows that,
for $g\geq8$, the inequality $s_{\Mov}(\cA_g)<g-1$ implies that every
divisor in $\cA_g$ is of general type: mobility supplies a modular form
not vanishing identically on any prescribed divisor, and the strict
slope inequality ensures extension of the resulting pluricanonical
tensors. 
The known results of \cite{CT} for $g=8$ and \cite{Mu} for $g=9$  
  give
\[
 s_{\Mov}(\cA_8)\leq\frac{53}{8},\qquad
 s_{\Mov}(\cA_9)\leq\frac{36}{5}.
\]

Together with Weissauer's result for $g\geq10$, this proves the assertion
on divisors, and his birational automorphism argument gives the claimed
triviality for $g\geq8$. The assertion in genus six is due to Wang
\cite{HW}.
\end{proof}


\subsection{A stronger version of the main theorem}

The results below on Hessian rank loci, Andreotti--Mayer loci
and loci of theta divisors with a point of multiplicity at least $3$
will need the following sharpening of \Cref{main-thm2}, which is the stronger, but more technical, main result of the paper.

\begin{mainthm}{A$^+$}[Generic immersivity of conormal Gauss map]\label{mainthm:conormal}
Let $X\subsetneq\cA_g$ be a reduced, irreducible, Hodge generic subvariety,
and let $Y\subset \PP(N^\vee_{\wti{X}/\HH_g})$ be a (non-empty) connected submanifold
that projects submersively to the nonsingular locus $\wti{X}_{\reg}$
of $\wti{X}$.
Then the restriction
\[
\gamma_Y\coloneqq\gamma_{\wti{X}/\HH_g}|_Y:Y\lra \PP(\Sym^2\CC^g)
\]
is generically immersive.
\end{mainthm}

Note that \Cref{main-thm2} corresponds to the
case where $Y$ is a connected component of
$\PP(N^\vee_{\wti{X}_{\reg}/\HH_g})$ in the above result.
As we will see below, \Cref{mainthm:conormal} is more flexible than \Cref{main-thm2} and will allow us to bound the dimensions of various loci in $\cA_g$ defined in terms of the geometry of the theta divisor.

\subsection{Hessian rank loci and theta-null sections}
Throughout the paper, we will always implicitly work on a sufficiently fine level cover when a universal theta divisor is needed, or even on $\HH_g$ when an analytic structure suffices, and only then descend the resulting loci to $\cA_g$. All loci considered below on $\cA_g$ (or sometimes defined on sufficiently fine level covers) will be taken with their reduced scheme structures.

We write
\[
p:\cX_g\lra\cA_g
\]
for the universal abelian scheme, and set
\[
 \Hess_{\tau,z}\coloneqq\bigl(\partial_{z_i}\partial_{z_j}\theta(\tau,z)\bigr)_{i,j}\,.
\]
We use $\mult_{\tau,z}\theta$ to mean the multiplicity of
the function $\theta(\tau,\cdot)$ at the point $z$ of the principally
polarized abelian variety (ppav) $A_\tau$
that corresponds to $\tau$.

For $0\leq r\leq g$, define the closed {\it{Hessian rank loci}}
\[
 \cS_{g,r}\coloneqq\{(\tau,z)\in\cX_g\ |\ \mult_{\tau,z}\theta\geq 2,
 \ \text{and}\ \rank\Hess_{\tau,z}\leq r\},\qquad 
 \cA_{g,r}\coloneqq p(\cS_{g,r}).
\]
Since these loci need not be smooth, components and dimensions will refer to their reduced supports. Note that $\cS_{g,g}$ and $\cS_{g,0}$ are the loci
of points of $\cX_g$ at which $\theta$ has multiplicity at least $2$ and $3$ respectively.

Let $\cE\subset\cX_g$ be the union of the even two-torsion sections on the chosen level cover, and put
\[
 \cS_{g,r}^{\null}\coloneqq\cS_{g,r}\cap\cE,  \qquad \cA^{\null}_{g,r}\coloneqq p(\cS_{g,r}^{\null}).
\]

We will use the following
\begin{notation}
For an irreducible variety $Z$ mapping dominantly to $X$, we write $\dim Z/X$ to mean the dimension of the generic fiber of $Z\rar X$.
\end{notation}

In \cite[\S4]{CvG} Ciliberto and van der Geer
investigate the image of the conormal Gauss map 
in order to estimate the dimension of the loci $\cS_{g,r}$.
The following result relies on a deeper analysis of the conormal Gauss map as in \Cref{mainthm:conormal}, strengthened by the Ax--Schanuel theorem 
(proven by Mok--Pila--Tsimerman \cite{MPT}). 

\begin{mainthm}{B}[Codimension bound for Hessian rank loci]\label{thm:singular-hessian-rank}
Let $1\leq r\leq g$, and let $Z$ be an irreducible closed subvariety of $\cS_{g,r}$, not entirely contained in $\cS_{g,r-1}$, such that $X\coloneqq p(Z)$ is Hodge generic in $\cA_g$. Then $\dim Z/X\leq g-r$ and
\begin{equation}\label{eq:singular-hessian-bound}
 \codim_{\cA_g}X\geq 1+\binom{g-r+1}{2}+\dim Z/X.
\end{equation}
Moreover, equality holds if and only if $Z$ is an irreducible component of $\cS_{g,r}$. In particular, if $Z\subset\cS_{g,r}^{\null}$, then equality holds if and only if $Z$ is an irreducible component of $\cS_{g,r}^{\null}$.
\end{mainthm}

%
%
%

The above formulation allows other singular points of the same
theta divisor to have smaller Hessian rank or higher multiplicity.
In particular, if the singular locus of the theta divisor
of the ppav parameterized by a general point of $X$ has dimension $k$,
then $\dim Z/X$ can be strictly smaller than $k$.
\Cref{prop:maximal-rank-corank} gives the precise lower bound
for the codimension of $X\subset\cA_g$ in terms of $g$, $r$ and $k$.

\subsection{On the codimension of Andreotti--Mayer loci}
For $k\geq 0$,  the {\it{Andreotti--Mayer loci}} in $\cA_g$, introduced by Andreotti--Mayer \cite{AM}, are
\[
 N_{g,k}\coloneqq\{A\in\cA_g:\dim\Sing\Theta_A\geq k\}.
\]
In particular $N_{g,0}=\cA_{g,g}$ in the notation of the previous subsection.

For components of $N_{g,k}$ whose general point is a ppav with endomorphism ring $\ZZ$, Ciliberto and van der Geer \cite{CvG} conjectured a codimension bound quadratic in $k$. They also conjectured in \cite[Conj.~1.1]{CvG} that, for $k=g-3$ and $k=g-4$,
equality only occurs for the hyperelliptic locus and the Jacobian locus, respectively. 
Kr\"amer, Meng, Popa and Schreieder \cite[Thm.~E]{KMPS26} recently proved that
$N_{g,g-3}\setminus N_{g,g-2}$ is precisely the locus of Jacobians of smooth hyperelliptic curves, settling the conjecture in this case.

As a consequence of a sharpened version of \Cref{thm:singular-hessian-rank} (given below as \Cref{prop:maximal-rank-corank}) and of  \Cref{thm:gk-hodge} below, we prove the conjectural bound from \cite{CvG} under the stronger Hodge genericity hypothesis.

\begin{maincor}{B1}[Codimension of Andreotti--Mayer loci] \label{thm:am-quadratic}
For any $1\leq k\leq g-3$, every Hodge generic irreducible component $X$ of $N_{g,k}$ satisfies
\[
 \codim_{\cA_g}X\geq\binom{k+2}{2}.
\]
Moreover, equality holds if and only if there exists an irreducible
component $Z$ of $\cS_{g,g-k}$, not contained in $\cS_{g,g-k-1}$,
such that $p(Z)=X$. In this case every such $Z\rar X$ has general fiber
of dimension $k$.
\end{maincor}

The weaker bound $\codim_{\cA_g}N_{g,k}\geq k+2$, for $1\le k\le g-3$, for all components (already in \cite{CvG0}) follows as \Cref{prp:am-basic}.

\subsection{A characterization of certain theta-null loci}
Let $\cM_g$ be the moduli space of curves of genus $g$, which has dimension $3g-3$, and write $j:\cM_g\to\cA_g$ for the Torelli map that sends a curve to its Jacobian. Let $\cM_g^{\hyp}$ be the hyperelliptic locus, which has dimension $2g-1$, and let $\cM_g^{\theta_{\null}}\subset\cM_g$ be the divisor of curves with an effective even theta characteristic. Denote by $\cJ_g$, $\cH_g$, and $\cJ_g^{\theta_{\null}}$
the closures in $\cA_g$ of $j(\cM_g)$, of $j(\cM_g^{\hyp})$, 
and of $j(\cM_g^{\theta_{\null}})$ respectively.

\begin{maincor}{B2}\label{cor:jacobian-rank-three}
For $g\geq3$ the following hold.
\begin{itemize}
\item[(i)] 
The Jacobian locus $\cJ_g^{\theta_{\null}}$ is an irreducible component of $\cA_{g,3}^{\null}$.
\item[(ii)] 
The component of $\cS_{g,3}\cap p^{-1}(\cH_g)$ that dominates $\cH_g$ is an irreducible component of $\cS_{g,3}$, not contained in $\cS_{g,2}$.
\item[(iii)]
For $1\leq h<g$ the product locus $\cD_{h,g-h}\coloneqq\IM(\cA_h\times\cA_{g-h}\to\cA_g)$ is an irreducible component of both $\cA_{g,2}^{\null}$ and $\cA_{g,2}$.
\end{itemize}
\end{maincor}

For $g\geq4$, the inclusion $\cH_g\subset\cJ_g^{\theta_{\null}}$ is strict, so $\cH_g$ is not a component of $\cA_{g,3}$. For $g=3$, the two loci coincide. Note also that we are not claiming that all components of $\cA_{g,2}^{\null}$ are decomposable. 

\subsection{Theta divisors with points of multiplicity at least three}
For $0\leq k\leq g-3$, consider the {\it{higher Andreotti--Mayer loci}}
\[
 G_k\coloneqq\{A\in\cA_g:
   \dim\{z\in A:\mult_z\Theta_A\geq3\}\geq k\}.
\]
In \cite[\S5]{GSMHM} it was conjectured that $\codim_{\cA_g}G_k\geq g+k$. 

Cubic polars of $\theta$ provide families of quadrics with controlled rank, and applying to them the techniques we develop for the conormal Gauss map yields the following.

\begin{mainthm}{C}[Higher Andreotti--Mayer loci]\label{thm:gk-hodge}
For any $g\geq3$ and $0\leq k\leq g-3$, every irreducible Hodge generic algebraic subvariety $X\subset G_k$ satisfies
\[
 \codim_{\cA_g}X\geq g+\binom{k+1}{2}.
\]
Moreover, for $k=0$ the bound holds for $G_0$ without the Hodge genericity assumption, and $\codim G_0=g$.
\end{mainthm}

Following \cite{GSMHM}, we denote by $(\partial\theta)_{\null}$ the locus of ppav whose theta divisor is singular at an odd two-torsion point.
Oddness makes the theta function and all its second $z$-derivatives vanish at that point, so that $(\partial\theta)_{\null}\subseteq G_0$. We are then able to resolve \cite[Conj.~1]{GSMHM}. A different, independent proof of this statement was also simultaneously developed by Klaus Hulek and the first named author \cite{GH}, without relying on Ax--Lindemann, but using the results of \cite{GMSMT} that are based on Ax--Schanuel; they were also able to prove that each irreducible component of the locus $(\partial\theta)_{\null}$ is reduced, as conjectured in \cite[Conj.~3.2]{GHclass}.

\begin{maincor}{C1}[Odd theta gradient vanishing loci]\label{cor:odd-gradient-pure}
For any $g\ge 3$, the locus $(\partial\theta)_{\null}$ has pure codimension $g$ in $\cA_g$.
\end{maincor}

\subsection{Structure of the paper}
In \Cref{sec:main-proof} we prove the main technical results on the conormal Gauss map (\Cref{main-thm2} and \Cref{mainthm:conormal}). In  \Cref{sec:divisor-proof} we derive the first consequence for gradient matrices of modular forms (\Cref{main-thm}), which implies the statement on the moving slope (\Cref{cor:moving-general}). In \Cref{sec:applications} we apply the polar construction to bound the codimension of Hodge generic Hessian rank loci (\Cref{thm:singular-hessian-rank}) and Andreotti--Mayer loci (\Cref{thm:am-quadratic}) and we discuss 
the examples of Jacobians, Jacobians with a theta null, and hyperelliptic Jacobians
(\Cref{cor:jacobian-rank-three}). Finally, in \Cref{sec:triple-points} we use cubic polars to bound the dimensions of Hodge generic $G_k$ loci (\Cref{thm:gk-hodge}), obtaining \Cref{cor:odd-gradient-pure} as a consequence.

\subsection{Role of AI}
We used ChatGPT 6 Astra, in long conversations on derivatives of theta functions and related topics, to develop the main technical result on the conormal Gauss map using Ax--Lindemann and Ax--Schanuel. The paper was entirely written by the authors, and then we used AI to check for errors in the final manuscript.

\subsection{Acknowledgements}
The second named author was partially funded by the INdAM research group GNSAGA. The second and third named authors were  partially funded by Sapienza research grants RG125199BF016DF7 and RG124191107557A4. We are grateful to Enrico Arbarello, Ciro Ciliberto, Gerard van der Geer, Klaus Hulek, and Edoardo Sernesi for enlightening discussions on these topics over the years. The first named author benefitted from ChatGPT for academic researchers provided by OpenAI.

\section{The main conormal theorem}\label{sec:main-proof}
We prove \Cref{main-thm2} by relating fibers of the conormal Gauss map to affine lines, and their images under uniformization to weakly special subvarieties.

\subsection{Conormal Gauss map}\label{sec:conormal}
Let $\Omega$ be an open subset of a complex vector space $V$ and let $M$ be a reduced, irreducible analytic subvariety of $\Omega$. Over the smooth locus $M_{\reg}$, its conormal bundle is
\[
N^\vee_{M_{\reg}/\Omega}\coloneqq\{(p,\varphi)\in M_{\reg}\times V^\vee\,|\,\varphi \in\Ann(T_p M)\}\,.
\]
We write $N^\vee_{M/\Omega}$ for its closure over $M$. 

\begin{remark}
We recall that the cotangent bundle $T^\vee\Omega=\Omega\times V^\vee$ carries a tautological one-form $\eta$ and a symplectic form $\omega=d\eta$. Over $M_{\reg}$, the conormal bundle has dimension equal to $\dim V$, and the restriction of $\eta$ to it vanishes. Hence the conormal bundle is Lagrangian.
\end{remark}

Let $\hat{\gamma}_{M/\Omega}:N^\vee_{M/\Omega}\rar V^\vee$ be the projection to the second factor. We then call the induced map
\[
\gamma_{M/\Omega}:
\xymatrix@R=0in{
\mathbb{P}(N^\vee_{M/\Omega})\ar[rr] && \PP(V^\vee)\\
(q,[\varphi])\ar@{|->}[rr] && [\varphi]
}
\]
the {\it{conormal Gauss map}}, and denote by $p_M:\PP(N^\vee_{M/\Omega})\rar M$ the natural projection.

If $M\subset\Omega$ is a smooth hypersurface, then $\gamma_{M/\Omega}$ can be identified with the standard Gauss map. Linearity of fibers is classical in the geometry of degenerate Gauss maps; see \cite[\S3.1]{AG}. 
Here by a {\it{line of $\Omega$}} we will mean a connected
component of the intersection of a line in $V$ with $\Omega$.

For the conormal Gauss map we have the following.
\begin{proposition}\label{prop:fibers}
Let $Y\subset \PP(N^\vee_{M_{\reg}/\Omega})$ be a connected submanifold that
submersively projects to $M_{\reg}$ under the map $p_M$.
Let $U\subset Y$ be the dense open subset on which the restriction
\[
\gamma_Y\coloneqq\gamma_{M/\Omega}|_Y:Y\lra \PP(V^\vee)
\]
achieves its maximal rank, denoted $\rho_\gamma$. Then the following hold.
\begin{itemize}
\item[(i)]
If $Y=\PP(N^\vee_{M_{\reg}/\Omega})$ and $q\in p_M(U)$, then
$M$ contains a germ of an affine subspace $L_q$ of $V$ 
of dimension $\dim Y-\rho_\gamma$ passing through $q$.
\item[(ii)]
If $\gamma_Y$ is not generically immersive, then
for every $q\in p_M(U)$
there exists an affine subspace $L_q$ of $V$ of positive dimension
such that there exists positive-dimensional irreducible component of $L_q\cap M$ containing $q$, of dimension strictly larger than $\dim M+\dim L_q-\dim V$.
\end{itemize}
\end{proposition}
\begin{proof}
Consider the lifts $\hat{U}\subset\hat{Y}$ of $U\subset Y$ in $N^\vee_{M/\Omega}$ and the restriction $\hat{\gamma}_Y$ of $\hat{\gamma}_{M/\Omega}$ to $\hat{Y}$.

Let $(q,\varphi)\in \hat{U}_\varphi\coloneqq\hat{\gamma}^{-1}_Y(\varphi)$. Up to shrinking $\hat{U}$ to a smaller open neighborhood of $(q,\varphi)$,
we can assume that $\hat{U}$ is connected, that $\hat{\gamma}_Y$ submersively projects $\hat{U}$ onto the submanifold $\Sigma\subset V^\vee$, and that $\hat{U}_\varphi$ projects isomorphically onto the submanifold $R_\varphi$ of $M$.

Let $v\in T_q R_\varphi$, so that $(v,0)\in T_{(q,\varphi)} \hat{U}_\varphi$.
For every $\dot\varphi\in T_\varphi \Sigma$ we can pick a lift $(v',\dot\varphi)$ in $T_{(q,\varphi)}\hat{U}$, and then we have
$0=\omega_{(q,\varphi)}\bigl((v,0),(v',\dot\varphi)\bigr)=-\dot\varphi(v)$. This implies that
\[
T_q R_\varphi\subseteq L_\varphi\coloneqq\Ann(T_\varphi\Sigma).
\]
We recall that $\dim R_\varphi=\dim \hat{U}-\dim\Sigma=\dim Y-\rho_\gamma$, and  define 
\[
L_q\coloneqq q+L_\varphi
\]
to be an affine subspace of $V$, of dimension $\dim L_\varphi=\dim \PP(V)-\rho_\gamma$.

(i) If $Y=\PP(N^\vee_{M_{\reg}/\Omega})$, then $R_\varphi$ and $L_\varphi$ have the same dimension, and so $T_q R_\varphi=L_\varphi$.
Hence $R_\varphi$ is an open subset of $L_q\cap \Omega$ that contains $q$ and is contained in $M$.

(ii) Since $\gamma_Y$ is not generically immersive, $\rho_\gamma<\dim Y$. Since $q\in R_\varphi\subseteq M\cap L_q$, a component of $M\cap L_q$ that contains $R_\varphi$ must have dimension at least $\dim R_\varphi=\dim Y-\rho_\gamma>0$. The conclusion follows from
\begin{align*}
\dim R_\varphi
 &=\dim \hat{U}-\dim\Sigma=\dim \hat{Y}+\dim \Ann(T_\varphi\Sigma)-\dim \Omega\\
 &> \dim M+\dim L_q-\dim \Omega
\end{align*}
since $\dim \hat{Y}> \dim M$.
\end{proof}
We will say that the conormal Gauss map $\gamma_{M/\Omega}$ is {\it{degenerate}} if its differential is not surjective at any point of $\PP(N^\vee_{M_{\reg}/\Omega})$. 

\begin{corollary}\label{cor:covered-lines}
Let $M\subset\Omega$ be a closed, reduced, analytically irreducible subvariety. If $\gamma_{M/\Omega}$ is degenerate, then a dense subset of $M$ is covered by lines of $\Omega$.
\end{corollary}
\begin{proof}
Let $U$ be an open dense subset of $\PP(N^\vee_{M_{\reg}/\Omega})$ on which the rank of $d\gamma_{M/\Omega}$ achieves its maximum $\rho_\gamma$.
Since $\rho_\gamma<\dim \PP(N^\vee_{M/\Omega})$, by \Cref{prop:fibers}(i) through every point of $p_M(U)$ there is a germ of an affine subspace of positive dimension entirely contained inside $M$. Since $M$ is closed analytic in $\Omega$, through every point of the dense subset $p_M(U)$ of $M$
there is a line of $\Omega$ entirely contained in $M$.
\end{proof}

\subsection{Subvarieties of $\cA_g$ and their conormal Gauss map}
Let $X\subsetneq\cA_g$ be a reduced, irreducible subvariety, and suppose that the conormal Gauss map $\gamma_{\wti{X}/\HH_g}$
associated to the preimage $\wti{X}$ of $X$ inside $\HH_g$ is degenerate. By \Cref{cor:covered-lines}, a dense open subset of $\wti{X}$
is then covered by lines of $\HH_g$. The union of images of these lines is then a Zariski dense subset $U$ of $X$.

\begin{lemma}\label{lemma:covered}
Let $X\subset\cA_g$ be a reduced irreducible subvariety such that its preimage $\wti{X}\subset\HH_g$ has degenerate conormal Gauss map $\gamma_{\wti{X}/\HH_g}$. Then the union of the positive-dimensional weakly special subvarieties of $\cA_g$ contained in $X$ is dense in $X$.
\end{lemma}
\begin{proof} 
By \Cref{cor:covered-lines} a dense subset of $\wti{X}$ is covered by lines
of $\HH_g$.
Since lines of $\HH_g$ are the intersection of algebraic subsets of $\Sym^2\CC^g$ with $\HH_g$, by the hyperbolic Ax--Lindemann conjecture proven in \cite[Thm.~1.6]{KUYAL} the Zariski closure of the image in $\cA_g$ of each line is weakly special (i.e.~totally geodesic). Hence the union of positive-dimensional weakly special subvarieties contained in $X$ is dense in~$X$.
\end{proof}
These two results prove the less technical statement of the main theorem.
\begin{proof}[Proof of \Cref{main-thm2}]
Since $X$ is irreducible and Hodge generic in $\cA_g$, Ullmo's result \cite[Thm.~1.3]{U} ensures that the union of positive-dimensional weakly special subvarieties of $\cA_g$ contained in $X$ is {\em not} Zariski dense in $X$ (see also \cite[Thm.~8.1]{KUYsurvey}). Since $X$ is reduced, by \Cref{lemma:covered} the conormal Gauss map $\gamma_{\wti{X}/\HH_g}$ must be non-degenerate.
\end{proof}

The example of $\HH_1\times\HH_{g-1}=\{\tau_{12}=\dots=\tau_{1g}=0\}$, which is an irreducible component of the preimage of $\cA_1\times\cA_{g-1}$, shows that at least for $g\ge 3$ the Hodge genericity assumption in \Cref{main-thm2} cannot be dropped.
Indeed, since the locus $\{\tau_{12}=\dots=\tau_{1g}=0\}$ is linear, 
its conormal space is constant, of dimension
$g-1$, and so the image of its conormal Gauss map is a linear subspace
$\PP^{g-2}\subsetneq\PP(\Sym^2\CC^g)$.

\smallskip
We now prove the stronger statement of the main theorem, using Ax--Schanuel as established by Mok--Pila--Tsimerman \cite{MPT}.

\begin{proof}[Proof of \Cref{mainthm:conormal}]
Let $U\subset Y$ be the dense locus at which $d\gamma_Y$ achieves its
maximal rank, and let $p_{\wti{X}}(U)$ be its image in $\wti{X}$.
Since $X$ is Hodge generic, there exists a point $\tau\in p_{\wti{X}}(U)$
such that $\pi(\tau)\in X$ is Hodge generic.

Suppose, for contradiction, that $\gamma_Y$ is not generically immersive. Then by \Cref{prop:fibers}(ii) there exists a positive-dimensional affine subspace $L_{\tau}$ of $\Sym^2\CC^g$ such that an irreducible component $R'_{\tau}$ of $L_{\tau}\cap\wti{X}$ contains $\tau$ and has dimension strictly larger than $\dim \wti{X}+\dim L_{\tau}-\dim \HH_g$.  Now the image of $R'_\tau$ in $X$ contains $\pi(\tau)$ and, by \cite[Thm.~1.1]{MPT}, is contained in a proper weakly special subvariety of $\cA_g$ of positive dimension, which is thus a slice of a product decomposition of a special
subvariety $S$. Since $\PGSp_{2g}$ is $\QQ$-simple, $S=\cA_g$ admits no non-trivial such decomposition, and so $S\subsetneq\cA_g$. Hence, the point $\pi(\tau)$ is contained in a proper special subvariety $S$ of $\cA_g$ of positive dimension, contradicting its Hodge genericity.
\end{proof}

\begin{remark}\label{rmk:quadrics-c}
Under the assumptions and notation from \Cref{mainthm:conormal}, let $Y\subset\PP(N^\vee_{\wti{X}/\HH_g})$ be a subvariety that projects submersively
to $\wti{X}$, and assume that $\gamma_Y$ takes values in the locus of quadrics of corank at least $c$, which is of codimension $\binom{c+1}{2}$ in $\PP(\Sym^2\CC^g)$. Then \Cref{mainthm:conormal} gives
\begin{equation*} 
 \codim_{\cA_g}X\geq\dim (Y/\wti{X})+1+\binom{c+1}{2}\,.
\end{equation*}
\end{remark}

\section{Divisors and the moving slope}\label{sec:divisor-proof}
In this section we derive \Cref{main-thm} from \Cref{main-thm2}. We first reduce to the case of an irreducible divisor in $\cA_g$ and establish invariance of condition $(\star)$ under real symplectic transformations.
If condition $(\star)$ fails for $D$, the Gauss map for $\wti{D}$
takes values in a hypersurface of $\PP(\Sym^2\CC^g)$, so \Cref{main-thm2} forces $D$ to be a special subvariety of $\cA_g$. The codimension bound then reduces the problem to genus two, where a direct calculation excludes the remaining case.

\subsection{Elementary reductions}
Given a holomorphic function $F:\HH_g\rar\CC$, define
\[
\Dg(F)\coloneqq\{F= \det(\pa F)=0\}
\] 
to be the locus in $Z(F)=\{F=0\}$ on which the gradient matrix is not invertible.

First we show that it is enough to treat one component of $Z(F)$ at a time.

\begin{lemma}\label{lemma:FG}
Let $Z'$ be an analytically irreducible component of $Z(F)$,
and let $G:\HH_g\rar\CC$ be a holomorphic function that is not identically zero on $Z'$.
Then $\Dg(F)$ contains $Z'$ if and only if $\Dg(F\cdot G)$ contains $Z'$.
\end{lemma}
\begin{proof}
Since $\pa (F\cdot G)=(\pa F)\cdot G+F\cdot (\pa G)$, we have
$\pa(F\cdot G)|_{Z'}=(G\cdot \pa F)|_{Z'}$.
Hence, $\det\left(\pa(F\cdot G)\right)|_{Z'}=\left(G^g\cdot \det(\pa F)\right)|_{Z'}$.
The conclusion follows, since $G$ does not vanish identically on $Z'$.
\end{proof}

Next we show that condition $(\star)$ is invariant under composition with $\Sp_{2g}(\RR)$.

\begin{lemma}[Invariance under $\Sp_{2g}(\RR)$]\label{lemma:invariance}
Let $F:\HH_g\rar\CC$ be any holomorphic function. Then
\[
\gamma\cdot \Dg(F)=\Dg(F\circ\gamma^{-1})
\]
for any $\gamma\in\Sp_{2g}(\RR)$. In particular, if $F$ is a modular form of weight $k$ (possibly with a character), then $\Dg(F\circ\gamma)=\Dg(F)$
for any $\gamma\in\Sp_{2g}(\ZZ)$.
\end{lemma}
\begin{proof}
Clearly, $Z(F\circ\gamma^{-1})=\gamma\cdot Z(F)$, while a direct computation gives 
\[
d(\gamma\cdot\tau)=(j(\gamma,\tau)^{-1})^T\cdot d\tau\cdot j(\gamma,\tau)^{-1},\qquad
dF=\tr(\pa F\cdot d\tau)\,.
\]
We thus deduce
\[
\pa(F\circ\gamma^{-1})_{\gamma\cdot\tau}=j(\gamma,\tau)\cdot (\pa F)_{\tau} \cdot j(\gamma,\tau)^T\,.
\]
Hence
\[
\det(\pa(F\circ\gamma^{-1}))_{\gamma\cdot\tau}=\det(j(\gamma,\tau))^2\det(\pa F)_{\tau}\,,
\]
and so $Z(\det(\pa(F\circ\gamma^{-1})))=\gamma\cdot Z(\det(\pa F))$, since $j(\gamma,\tau)$ is invertible. The last claim follows from the modular transformation law and \Cref{lemma:FG}, since the automorphy factor is nowhere zero.
\end{proof}

It follows in particular that, in dealing with an irreducible
divisor $D\subset\cA_g$, it is enough to examine a single
analytically irreducible component of $\wti{D}=\pi^{-1}(D)\subset\HH_g$.

\begin{corollary}\label{cor:all-D}
Let $D\subset\cA_g$ be an irreducible, reduced hypersurface, and let $F$
be the modular form (possibly with character) associated to $D$.
Then $\Dg(F)$ contains an analytically irreducible component of $\wti{D}$
if and only if $\Dg(F)=\wti{D}$.
\end{corollary}
\begin{proof}
Let $Z'$ be an analytically irreducible component of $\wti{D}$.
Since $D$ is irreducible, we have $\wti{D}=\Sp_{2g}(\ZZ)\cdot Z'$.
The conclusion follows by noting that, by \Cref{lemma:invariance}, the locus $\Dg(F)$ is $\Sp_{2g}(\ZZ)$-invariant.
\end{proof}

\subsection{Decomposable locus in $\cA_2$}
We now deal with the special case $g=2$, when $\cA_2$ has Shimura subvarieties of codimension one. Indeed, $\HH_2$ contains divisorial Hermitian symmetric subdomains,
and these are $\Sp_4(\RR)$-translates of the locus $\HH_1\times\HH_1$
of diagonal matrices. Note that $\HH_1\times\HH_1=Z(f)$, where $f\coloneqq\tau_{12}$.

\begin{proposition}\label{prop:genus2}
Let $D\subset\cA_2$ be an irreducible, reduced divisor whose preimage $\wti{D}$ consists of a union of some $\Sp_4(\RR)$-translates of $\HH_1\times\HH_1$. Then the modular form with character $F$ that defines $\wti{D}$ satisfies condition $(\star)$.
\end{proposition}
\begin{proof}
By \Cref{lemma:invariance}, after a real symplectic change of coordinates, it is enough to treat an analytically irreducible component of $\wti{D}$ equal to $\HH_1\times\HH_1$. This product is analytically irreducible and is defined by the function $f$. The transformed defining function can be written as $F=f\cdot F'$, where $F'$ does not vanish identically on $\HH_1\times\HH_1$, because $F$ is a reduced equation upstairs.
Since $\det(\pa f)=-1/4$, the locus $\Dg(f)$ does not contain $\HH_1\times\HH_1$, and so neither does $\Dg(F)$ by \Cref{lemma:FG}. Hence $F$ satisfies condition $(\star)$.
\end{proof}

\subsection{Special subvarieties and the divisor consequence}
The final ingredient for \Cref{main-thm} is the codimension bound for proper Hermitian symmetric subdomains.

\begin{proposition}\label{prop:large}
For $g\geq 2$, $\Sp_{2g}(\RR)$-translates of $\HH_h\times\HH_{g-h}$ are maximal under inclusion among proper Hermitian symmetric subdomains of $\HH_g$.
In particular, the maximal-dimensional such subdomains are $\Sp_{2g}(\RR)$-translates of $\HH_{g-1}\times\HH_1$, which have codimension $g-1$.
\end{proposition}
\begin{proof}
The whole argument relies on \cite{Sat}. Hermitian symmetric subdomains $\mathbb{D}$ of $\HH_g$ are associated to Lie subalgebras $\mathfrak{h}$ of real reductive groups of Hermitian type inside $\mathfrak{sp}_{2g}(\RR)$.

Note that $\mathfrak{sp}_{2h}(\RR)\times\mathfrak{sp}_{2g-2h}(\RR)$ is a
maximal proper subalgebra of $\mathfrak{sp}_{2g}(\RR)$, since its complement
$\RR^{2h}\otimes\RR^{2g-2h}$ is an irreducible 
$\mathfrak{sp}_{2h}(\RR)\times\mathfrak{sp}_{2g-2h}(\RR)$-module. 
A Hermitian symmetric
subdomain containing $\HH_h\times\HH_{g-h}$ has associated Lie algebra
containing $\mathfrak{sp}_{2h}(\RR)\times\mathfrak{sp}_{2g-2h}(\RR)$, and is thus either $\HH_h\times\HH_{g-h}$ or $\HH_g$.
This proves the first claim.

As for the dimension, there are two cases: either $\mathfrak{h}$ is contained (up to conjugation) in a product $\mathfrak{sp}_{2h}(\RR)\times\mathfrak{sp}_{2g-2h}(\RR)$ with $1\leq h\leq g-1$, or $H=\exp(\mathfrak{h})$ acts irreducibly on $\RR^{2g}$.

Consider first the product case. It is immediate to check that subdomains $\mathbb{D}$ that are maximal under inclusion are achieved by $\mathfrak{h}=\mathfrak{sp}_{2h}(\RR)\times\mathfrak{sp}_{2g-2h}(\RR)$, which correspond to $\Sp_{2g}(\RR)$-translates of $\HH_h\times\HH_{g-h}$. Hence those of largest dimension $d$ are achieved by $\mathfrak{h}=\mathfrak{sp}_{2g-2}(\RR)\times\mathfrak{sl}_2(\RR)$, which correspond to $\Sp_{2g}(\RR)$-translates of $\HH_{g-1}\times\HH_1$, for which $d=\frac{1}{2}g(g-1)+1$.

For the irreducible case, using \cite[p.~461, Table]{Sat} it can be checked that 
\begin{itemize}
\item[(i)]
in case $(I)_{p,q}$ with $p\geq q\geq2$ we have $g\geq p+q$ and so $\dim(\mathbb{D})=pq\leq g^2/4<d$
\item[(i')]
in case $(I)_{p,1}$ (exterior algebra representation) with $p\geq 2$ we have $\dim(\mathbb{D})=p\leq g-1<d$
\item[(ii)]
in case $(II)_p$ with $p\geq 5$ we have $g\geq 2p$ and $\dim(\mathbb{D})=\frac{1}{2}p(p-1)<d$
\item[(iii)]
in case $(III)_p$ we have $g\geq 2p$ and $\dim(\mathbb{D})=\frac{1}{2}p(p+1)<d$
\item[(iv)]
in case $(IV)_p$ with $p\geq 4$ we have $p\leq g$ and $\dim(\mathbb{D})=p<d$.
\end{itemize}
Hence the subdomain $\mathbb{D}$ of largest dimension is achieved by the translates of $\HH_{g-1}\times\HH_1$.
\end{proof}

\begin{proof}[Proof of \Cref{main-thm}]
By \Cref{lemma:FG} it is enough to consider a reduced, irreducible hypersurface $D$. Since $\wti{D}$ is then a divisor, the conormal Gauss map $\gamma_{\wti{D}/\HH_g}$ for $\wti{D}$ is naturally identified with the Gauss map
\[
[\pa F]:\xymatrix@R=0in{
\wti{D}\ar@{-->}[rr] && \PP(\Sym^2\CC^g)\\
x \ar@{|->}[rr] && [\pa F|_x]
}
\] 
whose indeterminacy locus is $\wti{D}\cap\{\partial F=0\}$.

Suppose, for contradiction, that condition $(\star)$ fails in that
$\det(\pa F)$ vanishes identically on some analytic irreducible
component of $\wti{D}=\{F=0\}$.
By \Cref{cor:all-D} the function $\det(\pa F)$ vanishes identically
on the whole $\wti{D}$, and so $[\pa F]$ takes values
in the hypersurface $\Delta\coloneqq\{\det=0\}$ of $\PP(\Sym^2\CC^g)$.
Hence $\gamma_{\wti{D}/\HH_g}=[\pa F]$ is degenerate.
By \Cref{main-thm2} the divisor $D$ is not Hodge generic in $\cA_g$.
It is therefore contained in a proper special subvariety of $\cA_g$;
since $D$ has codimension one, $D$ equals that subvariety.

A component $\wti{D}_i$ of $\wti{D}$
is consequently a Hermitian symmetric subdomain of $\HH_g$
of codimension one. By \Cref{prop:large}, we must have $g=2$
and $\wti{D}_i=\gamma\cdot (\HH_1\times\HH_1)$ for some $\gamma\in\Sp_4(\RR)$.
But this contradicts \Cref{prop:genus2}, thus proving the statement.
\end{proof}

\section{Polar quadrics and Hessian rank loci}\label{sec:applications}

In this section we prove the quadratic bound of \Cref{thm:am-quadratic} for the codimension of Hodge generic components of $N_{g,k}$ inside $\cA_g$, by applying our results on the conormal Gauss map to the family of polar quadrics associated with the singular locus of the theta divisor. 

We work on a sufficiently fine level cover of $\cA_g$ when needed, to have a well-defined universal family and a theta divisor, keeping the same notation for the base and its subvarieties.

\subsection{Polar quadrics along the theta singular locus}
For a family $X$ of ppav whose theta divisors have singular points of multiplicity $\mu$, polar quadrics are given by the set of second order partial derivatives of the order $\mu-2$ partial derivatives of the theta function at the singular points. For $\mu=2$ these are simply the Hessian quadrics. Using the heat equation, these quadrics determine elements in the conormal space of $X$. We recall the construction of \cite[Prop.~8.3 and Claim~8.7]{CvG} in the form needed below. First, though, we record the following elementary lemma.

\begin{lemma}\label{lem:simple}
Let $A$ be a simple ppav and $C\subset A$ a reduced, irreducible curve. 
Then the tangent lines $T_z C$, as $z$ varies in any non-empty open subset of
the smooth locus of $C$, span $T_o A$ under the trivialization
$TA\cong A\times T_oA$.
\end{lemma}
\begin{proof}
Let $\widehat{C}$ be the normalization of the closure of $C$ inside $A$, and let $\iota:\widehat{C}\rar A$ be the induced map. Since $A$ is simple, the nonconstant map $\widehat{C}\to A$ induces a surjection $J(\widehat{C})\twoheadrightarrow A$, and thus $\iota^*:H^{1,0}(A)\rar H^{1,0}(\widehat{C})$ is injective.
If the tangent lines to $C$ at all points of a non-empty open subset of the smooth locus
of $C$
belonged to a proper vector subspace $U$ of $T_o A\cong H^{1,0}(A)^\vee$, then a non-zero
$\varphi\in H^{1,0}(A)$ annihilating $U$ would satisfy $\iota^*\varphi=0$, giving a contradiction.
\end{proof}

Let $p:\cX_g\to\cA_g$ be the universal family of ppav, and let $\cS\subset\cX_g$ be the locus of fiberwise singular points of the universal theta divisor, that is the locus of $(A,z)\in\cX_g$ such that $z\in \Sing\Theta_A$.

\begin{proposition}\label{lem:am-polars}
Let $X\subset N_{g,0}$ be a reduced irreducible algebraic subvariety. Let $\cS'\subset \cS\cap p^{-1}(X)$ be an irreducible subvariety that dominates~$X$.  Let $S'_x\subset\Sing\Theta_A$ be an irreducible component of the fiber of $\cS'\to X$ over a general point $x$, and let $\mu\geq2$ be the multiplicity of $\Theta_A$ at a general point of $S'_x$. For fixed general $u_1,\dots,u_{\mu-2}\in T_o A$, at a point $z\in S'_x$ the polar quadric
\[
Q_z(v,w) \coloneqq \partial_v \partial_w \left(\partial_{u_1}\cdots\partial_{u_{\mu-2}}\theta\right)(\tau,z)
\]
induces a well-defined quadratic form on $T_z A$ and satisfies
\begin{equation}\label{eq:am-tangent-kernel}
 Q_z(T_z S'_x,T_z A)=0\,,
\end{equation}
and thus has $\corank Q_z\geq \dim S'_x$. Thus $Q_z$ can be viewed as an element of $T^\vee_x \cA_g$, belongs to $N^\vee_{X/\cA_g,x}$, and is non-zero at the general point of $S'_x$.
Furthermore, if a very general point $x\in X$ represents a simple ppav $A$,
then the rational map
\[
 \xymatrix@R=0in{
 S'_x\ar@{-->}[rr] && \PP(N^\vee_{X/\cA_g,x})\\
 z\ar@{|->}[rr]&& [Q_z]
}
\]
has finite fibers on its domain. In particular, its image has dimension equal to $\dim S'_x$.
\end{proposition}
\begin{proof}
We recall the local calculation in \cite[Prop.~6.3 and Prop.~8.3]{CvG},
working on $\HH_g\times\CC^g$. Let $A=A_\tau$ be the abelian variety that corresponds to $\tau\in \HH_g$. Denote by $\wti{X}$ the preimage of $X$ in $\HH_g$,
and by $\wti{\cS}'$ the preimage of
$\cS'$ in $\HH_g\times\CC^g$. We also let $\wti{S}'_\tau\coloneqq\wti{\cS}'\cap \ \big(\{\tau\}\times\CC^g\big)$. For a smooth point $z\in\wti{S}'_\tau$, for every tangent vector $\dot{z}\in T_z \wti{S}'_\tau$,
the derivative $\pa_{\dot{z}}\theta$ has multiplicity at least $\mu$
at $(\tau,z)$. Hence, $\pa_{\dot{z}}\pa_w\left(\pa_{u_1}\cdots\pa_{u_{\mu-2}}\theta\right)$ vanishes at $(\tau,z)$. This proves \eqref{eq:am-tangent-kernel}.\\

There is a smooth dense open subset $\wti{\cS}^\circ$ of $\wti{\cS}'$ on which the projection to $\wti{X}$ is submersive and the theta divisor has multiplicity exactly $\mu$; take some $(\tau,z)\in \wti{\cS}^\circ$. Given $\dot\tau\in T_\tau \wti{X}$, choose a lift
$\ti{\dot{\tau}}=(\dot\tau,\dot z)\in T_{(\tau,z)}\wti{\cS}'$, so that then $\pa_{\ti{\dot{\tau}}}\theta=\pa_{\dot{z}}\theta+\pa_{\dot{\tau}}\theta$ has multiplicity at least $\mu$ at $(\tau,z)$. Since $\pa_{\dot{z}}\theta$ has multiplicity at least $\mu-1$ at the point $(\tau,z)$, it follows that $\pa_{\dot{\tau}}\theta$ has multiplicity at least $\mu-1$ at $(\tau,z)$, and hence $\pa_{\dot{\tau}}\left(\pa_{u_1}\dots\pa_{u_{\mu-2}}\theta\right)=0$ at $(\tau,z)$.

Viewing $Q_z$ as an element of $T^\vee_\tau \HH_g$, the heat equation gives
\[
Q_z(\dot{\tau})=4\pi i \cdot\pa_{\dot{\tau}}\left(\pa_{u_1}\dots\pa_{u_{\mu-2}}\theta\right)\,.
\]
It follows that $Q_z$ vanishes on $T_\tau \wti{X}$, that is $Q_z\in N^\vee_{\wti{X}/\HH_g,\tau}$.

Since $\wti{S}'_\tau$ consists of points of multiplicity at least $\mu$, the map $z\mapsto Q_z$ is well-defined and descends to a non-zero algebraic  section of $\cO(\Theta)\otimes \Sym^2\CC^g$ over an open subset of $S'_x$. This defines an algebraic rational map 
$S'_x\dashrightarrow \PP(N^\vee_{X/\cA_g,x})$, which has finite fibers by \cite[Claim~8.7]{CvG}. 
Indeed, suppose for contradiction that, for a very general point $x\in X$ representing
a ppav $A$, the fiber of $S'_x\dashrightarrow\PP(N^\vee_{X/\cA_g,x})$ over $[Q]$ contains a curve $C$. But then the tangent lines to $C$ at its general point would lie in $\ker(Q)$, contradicting \Cref{lem:simple}.
\end{proof}

We stress that the conormality calculation in this proof applies to any smooth local family of theta singularities of constant multiplicity $\mu$ that projects submersively to a smooth open subset of $\wti{X}$. It does not require the family to be a component of the full singular incidence, nor does it require $A$ to be simple. The conormality conclusion holds for
arbitrary fixed contraction directions: though along some contraction directions the polar
quadric may be zero, general directions ensure non-vanishing.

\subsection{Codimension bound for Hessian rank loci}\label{sec:hessian-rank}
We use the incidence $\cS_{g,r}$ and the projection $p:\cX_g\to\cA_g$ of the introduction, on a fine level cover when necessary. 
\begin{lemma}\label{lemma:codimension-S}
For any $1\le r\le g$, every irreducible component $Z'$ of $\cS_{g,r}$ or of $\cS^{\null}_{g,r}$, not entirely contained in $\cS_{g,r-1}$, satisfies
\[
\dim Z'\geq d_r\coloneqq\frac{g(g+1)}{2}-1-\binom{g-r+1}{2}.
\]
\end{lemma}
\begin{proof}
We work at a point $(\tau,z)$ of the lift $\wti{Z}'\subset \HH_g\times\CC^g$ where $\Hess_{\tau,z}$ has rank exactly $r$. Then after a fixed linear change of coordinates of $\CC^g$,
\[
 \Hess_{\tau,z}=\begin{pmatrix}B &C\\C^t&D \end{pmatrix}, \qquad \text{with $B$ invertible $r\times r$}
\]
and the rank $r$ condition is equivalent to $D-C^tB^{-1}C=0$, which thus gives $\binom{g-r+1}{2}$ equations.

Near this point, $\cS_{g,r}$ is locally defined by these $\binom{g-r+1}{2}$ equations, together with the equation $\theta=0$, and the $g$ equations $d_z\theta=0$. Thus each of its local irreducible components has codimension at most $g+1+\binom{g-r+1}{2}$ in $\HH_g\times\CC^g$. For $\cS_{g,r}^{\null}$, the first order $z$-derivatives of the corresponding theta function with characteristic vanish by parity, and the incidence is therefore cut out by the $g$ equations that $z$ is a two-torsion point, by the vanishing of the corresponding theta constant, and by the same rank equations, which gives the same rank count.
\end{proof}

\begin{proof}[Proof of \Cref{thm:singular-hessian-rank}]
Restrict to a smooth dense open subset of $Z$ (which we will still denote $Z$) such that $X=p(Z)$ is smooth, $p$ is submersive and the rank of $\Hess$ at every point of $Z$ is exactly $r$. Consider lifts $\widetilde{X}\subset\HH_g$ and
$\widetilde{Z}\subset\HH_g\times\CC^g$.
Since for $(\tau,z)\in \widetilde{Z}$ and $v\in T_z \wti{Z}_\tau$ we have
\begin{equation}\label{eq:hessian-fiber-kernel}
 \Hess_{\tau,z}(v,-)=0,
\end{equation}
it follows that $\dim Z/X\leq g-r$.

By \Cref{lem:am-polars}, each $\Hess_{\tau,z}$ determines a nonzero element of $N^\vee_{\widetilde{X}/\HH_g}$. Hence there is a map
\[
 \psi:  \xymatrix@R=0in{
 \wti{Z}\ar[rr] && \PP(N^\vee_{\wti{X}/\HH_g})\\
 (\tau,z)\ar@{|->}[rr] && (\tau,[\Hess_{\tau,z}])}
\]
with zero-dimensional general fibers, since a very general point of the Hodge generic locus $X$ represents a simple ppav, so that \Cref{lem:am-polars} applies.

The image under $\psi$ of a small open subset of $\wti{Z}$ on which $d\psi$ is injective
is a smooth submanifold $Y\subset\PP(N^\vee_{\wti{X}/\HH_g})$ with $\dim Y=\dim Z$, that projects submersively to $\wti{X}$. By \Cref{mainthm:conormal}, the conormal Gauss map on $Y$
is generically immersive, and its image lies in the subvariety
\[
\Delta_r\coloneqq\left\{[Q]\in\PP(\Sym^2\CC^g)\ |\ \rank Q\leq r\right\}
\]
of dimension
\[
 d_r=\frac{g(g+1)}{2}-1-\binom{g-r+1}{2}=\frac{r(2g-r+1)}{2}-1.
\]
Therefore $\dim Z\leq d_r$, which is equivalent to \eqref{eq:singular-hessian-bound}.

If $Z$ is an irreducible component of $\cS_{g,r}$, then $\dim Z\geq d_r$ by \Cref{lemma:codimension-S}, and thus  $\dim Z=d_r$. Conversely, if $\dim Z=d_r$, and $Z'$ is an irreducible component of $\cS_{g,r}$ containing $Z$,  then the above argument applies to $Z'$ and gives $\dim Z'\leq d_r=\dim Z$, whence $Z'=Z$.

For components of $\cS^{\null}_{g,r}$, the same argument applies verbatim.
\end{proof}

\begin{remark}\label{rem:S-N}
Let $S'_A$ be an irreducible component of $\Sing\Theta_A$, and let $r'$ be the generic rank of $\Hess$ along $S'_A$. At a general smooth point $z\in S'_A$
\[
T_z S'_A\subseteq\ker \Hess_{A,z}
\]
and so $r'\leq g-\dim S'_A$. The condition $X\subset N_{g,k}$ ensures the existence of such a component $S'_A$ for a general $A\in X$, but it does not impose the same bound for $\rank\Hess$ at other singular points of $\Theta_A$.
\end{remark}
The distinction between the dimension of a chosen family and that of the entire singular locus is essential when comparing the two bounds.

\begin{proposition}\label{prop:maximal-rank-corank}
Let $Z$ be an irreducible closed subvariety of $\cS_{g,r}$ with $r\geq 1$, not entirely contained in $\cS_{g,r-1}$, such that $X=p(Z)$ is Hodge generic in $\cA_g$. Suppose that, for general $A\in X$, the fiber $Z_A$ is a union of components of $\Sing\Theta_A$ of dimension
$k=\dim\Sing\Theta_A$. Then denoting $\delta\coloneqq g-r-k\geq0$, the following inequality holds:
\begin{equation}\label{eq:corank-defect}
 \codim_{\cA_g}X-\binom{k+2}{2} \geq\frac{\delta(2k+\delta+1)}2\,,
\end{equation}
with equality if and only if $Z$ is an irreducible component of $\cS_{g,r}$. Consequently,
\[
 \codim_{\cA_g}X=\binom{k+2}{2}
 \quad\Longleftrightarrow\quad
 \left\{\begin{array}{l}
 Z\text{ is an irreducible component of }\cS_{g,r}, \text{ and}\\
 r+k=g.
 \end{array}\right.
\]
Moreover, $r+k=g$ is equivalent to the natural singular scheme
of $\Theta_A$ being generically reduced along the chosen components.
\end{proposition}
\begin{proof}
It was observed in \Cref{rem:S-N} that $\delta\geq 0$. Since $k=\dim Z/X$ and $g-r=k+\delta$,
the codimension bound for $X$ in \Cref{thm:singular-hessian-rank} reads
\[
 \codim_{\cA_g}X \geq1+\binom{k+\delta+1}{2}+k =\binom{k+2}{2}+\frac{\delta(2k+\delta+1)}2,
\]
and the equality criterion also follows from \Cref{thm:singular-hessian-rank}.

For the scheme-theoretic interpretation, fix a general $A\in X$ and a general point $z$ of a chosen component. The natural singular scheme is locally defined by $\theta$ and its first order $z$-derivatives. Hence
\[
 T_z(\Sing\Theta_A)_{\scheme}=\ker \Hess_{A,z},
\]
see also \cite[Prop.~4.4]{CvG}. Since $\Sing\Theta_A$ has dimension $k$ at $z$, the equality $g-r=k$ is equivalent to the singular scheme being regular at its general point, which is reducedness.
\end{proof}

\begin{remark}
The fact that $Z$ is a component of $\cS_{g,r}$ does not by itself imply $r+k=g$. For example,
$Z=p^{-1}(\cJ_4^{\theta_{\null}})\cap \cS_{4,3}^{\null}$ dominates $X=\cJ_4^{\theta_{\null}}$ with $0$-dimensional fibers, and moreover $Z$ is a component of $\cS_{4,3}$, satisfying $r+k=3<g=4$.
\end{remark}

\begin{proof}[Proof of \Cref{thm:am-quadratic}]
Denote $\ell\coloneqq\dim\Sing\Theta_A\ge k$ for general $A\in X$. Since $X$ is Hodge generic, the ppav parameterized by its general point is indecomposable, and thus by \cite{EL} $\ell\leq g-3$. Let $Z\subset\cS_{g,g}\cap p^{-1}(X)$ be a reduced irreducible component dominating $X$, whose general fiber is a union of $\ell$-dimensional components of $\Sing\Theta_A$. By \Cref{rem:S-N}, the generic Hessian rank $r$ along $Z$ satisfies
$r\leq g-\ell$.

If $r\geq1$, then by \Cref{prop:maximal-rank-corank}
\[
 \codim_{\cA_g}X\geq\binom{\ell+2}{2}\geq\binom{k+2}{2}.
\]
If $r=0$, then $X\subset G_\ell$, which by \Cref{thm:gk-hodge} gives
\[
\codim_{\cA_g}X\geq g+\binom{\ell+1}{2}>\binom{\ell+2}{2}\geq\binom{k+2}{2}.
\]
If equality holds, we must have $r\geq1$ and $\ell=k$, which by the equality criterion of \Cref{prop:maximal-rank-corank} implies that $r=g-k$ and that~$Z$ is an irreducible component of $\cS_{g,g-k}$ not contained in $\cS_{g,g-k-1}$.

Conversely, suppose there exists such a reduced irreducible component $Z$ with $p(Z)=X$. Then by \Cref{thm:singular-hessian-rank} we have $\dim Z/X\leq k$, and
\[
 \codim_{\cA_g}X=1+\binom{k+1}{2}+\dim Z/X\leq\binom{k+2}{2}.
\]
The bound above then shows that this must in fact be an equality, and that $\dim Z/X=k$.
\end{proof}

Combining \Cref{thm:am-quadratic} with \Cref{prop:large} recovers the bound of \cite[Thm.~8.6(i)]{CvG} without using the Hodge genericity assumption.

\begin{corollary}\label{prp:am-basic}
For any $1\leq k\leq g-3$ the codimension of the Andreotti--Mayer locus satisfies $\codim_{\cA_g}N_{g,k}\geq k+2$.
\end{corollary}
\begin{proof}
Let $X$ be an irreducible component of $N_{g,k}$. If $X$ is Hodge generic, then
\[
 \codim_{\cA_g}X\geq\binom{k+2}{2}\geq k+2
\]
by \Cref{thm:am-quadratic}, while if $X$ is contained in a proper special subvariety $S\subsetneq\cA_g$, then by \Cref{prop:large} $\codim S\ge g-1$, and thus $\codim_{\cA_g}X\geq g-1\geq k+2$.
\end{proof}

\subsection{Jacobians with a theta null, hyperelliptic Jacobians, and decomposable loci}
We now focus on theta divisors of Jacobians. Recall that $\cM_g^{\theta_{\null}}\subset\cM_g$ is an irreducible divisor for $g\geq3$ by \cite[Thm.~2.4]{Tei88}. At its general point there is a unique effective even theta characteristic, which has $h^0=2$ by \cite{Tei87} and \cite[\S1 and Rem.~2.1]{Tei88}. In particular $\dim \cJ_g^{\theta_{\null}}=3g-4$. For the hyperelliptic locus, we recall that $\cM_g^{\hyp}$ is irreducible of dimension $2g-1$, and the closure of its image $\cH_g$ in $\cA_g$ is Hodge generic by \cite{ACampo}.

\begin{proof}[Proof of \Cref{cor:jacobian-rank-three}]
(i) A point in $\cM_g^{\theta_{\null}}$ corresponds to a smooth curve $C$
with an effective even theta characteristic $L$. If $h^0(C,L)\geq4$, the Riemann theta singularity theorem implies that the Hessian at the corresponding point $z$ of $\Theta_C$ is zero. If $h^0(C,L)=2$, the computations in \cite{AM} and \cite{Kempf} (see also \cite[p.~261]{ACGH})
show that $\Hess_{J(C),z}$ has rank exactly $3$. It follows that $\cJ_g^{\theta_{\null}}\subseteq\cA_{g,3}^{\null}$.

Let $X$ be an irreducible component of $\cA_{g,3}^{\null}$ containing $\cJ_g^{\theta_{\null}}$, so in particular $X$ is Hodge generic since it contains $\cH_g$.
Working on a finite level cover, we can find a theta characteristic $\cL$ on the universal curve $\cC_g^{\theta_{\null}}\rar \cM_g^{\theta_{\null}}$ such that $h^0(C,\cL|_C)=2$, and thus $\rank\Hess_{J(C),m}=3$ for general $C\in\cM_g^{\theta_{\null}}$, where $J(C)$ is its Jacobian, and $m$ is the theta characteristic corresponding to $\cL|_C$. 
Since $p$ is proper, an irreducible component $Z$ of $\cS_{g,3}^{\null}\cap p^{-1}(X)$
that dominates $X$ meets the fiber over $J(C)$ for a general $C\in\cM_g^{\theta_{\null}}$.
Since $\cL|_C$ is the unique effective even
theta characteristic of $C$, this intersection is the point $m$, where the
Hessian has rank $3$. Hence $Z\not\subset\cS_{g,2}$.
Applying \Cref{thm:singular-hessian-rank} gives $\dim X\leq 3g-4=\dim \cJ_g^{\theta_{\null}}$,
and so $X=\cJ_g^{\theta_{\null}}$.

\smallskip
(ii) Let $C$ be a hyperelliptic curve of genus $g\geq3$. By \cite[\S1.5, p.~212(d)]{AM}
singular points of $\Theta_C$ of multiplicity $2$ form a $(g-3)$-dimensional irreducible family, and at these points the rank of $\Hess$ is exactly $3$. 
Hence an irreducible component $Z^{\hyp}$ of $\cS_{g,3}\cap p^{-1}(\cH_g)$ that dominates $\cH_g$ has dimension $(2g-1)+(g-3)=3g-4=d_3$. By the equality criterion in \Cref{thm:singular-hessian-rank},
it is a component of $\cS_{g,3}$.

\smallskip
(iii) Lifting the problem to $\HH_g\times\CC^g$, let $\tau=\tau_h\oplus\tau_{g-h}\in \HH_h\times\HH_{g-h}$. For odd characteristics $m_1,m_2$ on the two factors, the
combined characteristic $m=(m_1,m_2)$ is even, and
\[
 \theta_m(\tau_h\oplus\tau_{g-h},(z_1,z_2))=\theta_{m_1}(\tau_h,z_1)\cdot\theta_{m_2}(\tau_{g-h},z_2),
\]
for $z_1\in\CC^h$ and $z_2\in\CC^{g-h}$. 

Consequently $\theta_m(\tau_h\oplus\tau_{g-h},0)=0$ and
\[
 \Hess_{\tau,m}=d\theta_{m_1}(\tau_h,0)\otimes d\theta_{m_2}(\tau_{g-h},0)+
 d\theta_{m_2}(\tau_{g-h},0)\otimes d\theta_{m_1}(\tau_h,0)\,,
\]
which has rank at most $2$, and exactly $2$ if $d\theta_{m_1}(\tau_h,0)$ and $d\theta_{m_2}(\tau_{g-h},0)$ are non-zero vectors. It follows that $\cD_{h,g-h} \subset\cA_{g,2}^{\null}\subset\cA_{g,2}$.
Since all odd theta gradients are nonzero at the general point of each factor, $\rank\Hess_{A,m}=2$ for the general $A\in\cD_{h,g-h}$ and for both $m_1,m_2$ odd.

Let $X$ be an irreducible component of $\cA_{g,2}$ containing $\cD_{h,g-h}$, and suppose that the inclusion is strict. Then $\dim X>\dim\cD_{h,g-h}$, and the maximality under inclusion
in \Cref{prop:large} implies that $X$ is Hodge generic. For a general product in $\cD_{h,g-h}$, both factors have smooth theta divisors, and thus all singular points of the product theta divisor have Hessian rank exactly two. Thus $\cD_{h,g-h}$, and hence $X$, is not
contained in $\cA_{g,1}$. Choose an irreducible component $Z$ of $\cS_{g,2}\cap p^{-1}(X)$
dominating $X$. Since its generic Hessian rank is two, \Cref{thm:singular-hessian-rank} gives $\dim X\leq\dim Z\leq2g-2$, which contradicts
\[
 \dim X>\dim\cD_{h,g-h} =\frac{h(h+1)+(g-h)(g-h+1)}2\geq2g-2.
\]
Consequently $\cD_{h,g-h}$ is an irreducible component of $\cA_{g,2}$. The inclusions $\cD_{h,g-h}\subset\cA_{g,2}^{\null}\subset\cA_{g,2}$ then show that it is also a component of $\cA_{g,2}^{\null}$.
\end{proof}

\begin{corollary}\label{cor:hessian-family-examples}
The following irreducible, Hodge generic loci admit dominating families of points of multiplicity $2$ of the universal theta divisor in $\cX_g|_X$, of relative
dimension $f$ over $X$, and with $\Hess$ of rank $r$ at their general point:
\[
\begin{array}{c|c|c|c|c}
 X & \text{range} & r & f & \dim X\ =\ d_r-f\\ \hline
 \cJ_g & g\geq4 & 4 & g-4 & 3g-3\\
 \cJ_g^{\theta_{\null}} & g\geq3 & 3 & 0 & 3g-4\\
 \cH_g & g\geq3 & 3 & g-3 & 2g-1
\end{array}
\]
The closure of each irreducible component of these families that
dominates $X$ is an irreducible component of $\cS_{g,r}$.
For $X=\cJ_g$ with $g\geq5$, and for $X=\cH_g$,
the dominating component is unique.
For $X=\cJ_g^{\theta_{\null}}$, uniqueness holds in
$p^{-1}(X)\cap\cS_{g,3}^{\null}$.
For $g=4$, the dominating incidence over $\cJ_4$ is generically $2:1$
on the chosen fine level cover.
\end{corollary}

In the above result,
uniqueness is understood over $\cA_g$ or, equivalently, over a fixed
irreducible component of the preimage of $X$ in the chosen level cover.

\begin{proof}[Proof of \Cref{cor:hessian-family-examples}]
Note that all the above loci are Hodge generic, since they contain $\cH_g$.

As for the locus $\cJ_g$, we recall that, by \cite{AM},
for a general smooth curve $C$ of genus $g\geq5$,
the variety $W^1_{g-1}(C)$ is irreducible, of dimension $g-4$, 
and its general point $L$
has $h^0(L)=h^0(K_C\otimes L^{-1})=2$.
For a general smooth curve $C$ of genus $g=4$, $W^1_3(C)$ consists of the two trigonal pencils
cut out by the two rulings of the smooth canonical quadric.
The dominating incidence is therefore generically $2:1$ over $\cJ_4$.
In both cases, the Gieseker--Petri theorem shows that the product map
\[
 H^0(L)\otimes H^0(K_C\otimes L^{-1})\longrightarrow H^0(K_C)
\]
is injective \cite{ACGH}, and so again by \cite{AM} (or by \cite{Kempf})
$\rank \Hess=4$ at the general point of  any component $p^{-1}(\cJ_g)\cap \cS_{g,4}$ that dominates $\cJ_g$.

The analysis of the cases $\cJ_g^{\theta_{\null}}$ and $\cH_g$
is in \Cref{cor:jacobian-rank-three}(i-ii).

In all three cases $\dim X+f=d_r$, so the closure $Z$
of an irreducible component of the indicated family of double points dominating $X$
has dimension $d_r$ and is a component of $\cS_{g,r}$ 
by \Cref{thm:singular-hessian-rank}.

For $X=\cJ_g$ with $g\geq5$ (resp.~for $X=\cH_g$), there is a unique such $Z$ since
the general fiber of $\cS_{g,4}$ (resp.~of $\cS_{g,3}$) over $X$ is irreducible.
For $X=\cJ_g^{\theta_{\null}}$ 
the general fiber of $\cS_{g,3}^{\null}$ over $\cJ_g^{\theta_{\null}}$
consists of one point. Hence again there exists a unique component $Z$
that dominates $X$.
\end{proof}

\section{Points of multiplicity at least three}\label{sec:triple-points}
We prove a codimension bound for loci of ppav whose theta divisors have a point of multiplicity (at least) 3 by investigating the space of all quadratic polars of a cubic. 
The key result is \Cref{lem:g0-cubic-polars}, which produces a $(g-c)$-dimensional vector space of polar quadrics of corank at least $c$, which yields the results on the dimension of the fiber and corank discussed in \Cref{rmk:quadrics-c}.

We recall that $\cS_{g,0}\subset\cX_g$ is the closed locus of points $(A,z)$ with $\mult_z\Theta_A\geq3$, so that $G_0=p(\cS_{g,0})$. The local equations for $\cS_{g,0}$ are 
\[
 \theta(\tau,z)=\partial_{z_i}\theta(\tau,z)=\partial_{z_i}\partial_{z_j}\theta(\tau,z)=0
 \qquad(1\leq i,j\leq g).
\]
It then follows from the heat equation that $\cS_{g,0}$ is the singular locus of the total universal theta divisor.

\subsection{Cubic polars in the conormal space} 
Let $X\subset G_0$ be an irreducible subvariety and let $\cS'$ be an irreducible component of $p^{-1}(X)\cap \cS_{g,0}$ that dominates $X$. Up to shrinking $\cS'$ to dense open subsets, we can assume that $\cS'\rar X_{\reg}$ is a submersion of manifolds, and that $\theta$ has constant multiplicity, say $\mu\geq 3$, at all points of $\cS'$.

Let $\wti{X}\subset\HH_g$ and $\wti{\cS}'$ be their lifts (so that $\wti{\cS}'$ dominates $\wti{X}$). Fix directions $u_1,\dots,u_{\mu-3}\in\CC^g$ such that the symmetric trilinear form
\[
C_{\tau,z}(v_1,v_2,v_3)\coloneqq\partial_{v_1}\partial_{v_2}\partial_{v_3}\left(
 \partial_{u_1}\cdots\partial_{u_{\mu-3}} \theta\right)(\tau,z)
\]
does not vanish at the general $(\tau,z)\in\wti{\cS}'$. For every $v\in\CC^g$ we denote by $Q_{\tau,z,v}$ the polar quadric defined by
\[
Q_{\tau,z,v}(v_2,v_3)\coloneqq C_{\tau,z}(v,v_2,v_3)
\]
and let 
\[
\wti{K}_{\tau,z}\coloneqq\{v\in\CC^g\,|\,Q_{\tau,z,v}=0\}\subset\CC^g,\qquad
\wti{W}_{\tau,z}\coloneqq\{Q_{\tau,z,v}\,|\, v\in\CC^g\}\subset\Sym^2\CC^g.
\]

\begin{lemma}\label{lem:g0-cubic-polars}
Let $X\subset G_0$ be a reduced irreducible algebraic subvariety. On a smooth Zariski-open subset $\wti{\cS}^\circ$ of $\wti{\cS}'$ the vector spaces $\wti{K}_{\tau,z}$ and $\wti{W}_{\tau,z}$ form holomorphic subbundles 
\[
\wti{\cK}\subset\wti{\cS}^\circ\times\CC^g, \qquad
\wti{\cW}\subset p^*N^\vee_{\wti{X}_{\reg}/\HH_g}
\]
over $\wti{\cS}^\circ$ of ranks $c\in [0,g-1]$ and $g-c$ respectively.

Moreover $\wti{K}_{\tau,z}\subseteq\ker(Q_{\tau,z,v})$ for all $v\in\CC^g$, and so quadrics in $\wti{\cW}$ have corank at least $c$.
\end{lemma}

\begin{proof}
Recall that the conormality calculation in \Cref{lem:am-polars} gives
\[
 Q_{\tau,z,v}\in N^\vee_{\wti{X}/\HH_g,\tau} \qquad\text{for every $v\in \CC^g$.}
\]
Restrict to an open subset $\wti{\cS}^\circ$ of $\wti{\cS}'$ where the holomorphic linear map
$v\mapsto C_{\tau,z}(v,\cdot,\cdot)$ has constant rank. Its kernel and image are then subbundles, of ranks $c$ and $g-c$, respectively. Since the directions $u_1,\dots,u_{\mu-3}$ were chosen in such a way that $C_{\tau,z}\neq 0$, we have $c\leq g-1$. Finally, for $k\in \wti{K}_{\tau,z}$ and $v,v_3\in\CC^g$,  the symmetry gives
\[
 Q_{\tau,z,v}(k,v_3)=C_{\tau,z}(v,k,v_3)=C_{\tau,z}(k,v,v_3)=0
\]
and so $\wti{K}_{\tau,z}\subset \ker(Q_{\tau,z,v})$ for any $v$.
\end{proof}

We will use the following elementary fact about cubics.
\begin{lemma}\label{lem:g0-mixed-cubic}
Let $E=E_1\oplus E_2$ be a vector space, and let $C$ be a symmetric trilinear form on $E$ such that its polar quadric $C(v,\cdot,\cdot)$ vanishes on
$E_1\otimes E_1$ and on $E_2\otimes E_2$ for all $v\in E$. Then $C=0$.
\end{lemma}
\begin{proof}
Pick a basis of $E$ contained in $E_1\cup E_2$. Evaluating $C$ on triples of vectors in this basis, up to reordering, we obtain $C(v_i,u_j,w_j)$ with $v_i\in E_i$ and $u_j,w_j\in E_j$, which vanishes by hypothesis. Hence $C=0$.
\end{proof}

\subsection{Codimension bound for $G_k$}
To bound the codimension of $G_k$, we use \Cref{lem:g0-cubic-polars}, which at each point provides a vector space of conormal quadrics of corank at least $c$ and of dimension $g-c$.

\begin{proof}[Proof of \Cref{thm:gk-hodge}]
Let $\cS'\subset\cS_{g,0}\cap p^{-1}(X)$ be a reduced irreducible variety dominating $X$, with $\ell\coloneqq \dim \cS'/X\ge k$. As in \Cref{lem:g0-cubic-polars}, there exists a smooth open subset $\wti{\cS}^\circ\subset\wti{\cS}'$ 
on which the projection to $\wti{X}_{\reg}$ is submersive, on which the multiplicity $\mu\geq 3$ of $\theta$ is constant, and on which there exist constant directions $u_1,\dots,u_{\mu-3}\in\CC^g$ such that the ranks of the bundles $\wti{\cK}$ and $\wti{\cW}$ (defined in \Cref{lem:g0-cubic-polars}) are also constant, and equal to $c$ and $g-c$ respectively, and $\wti{\cW}$ consists of quadrics of corank at least $c$.

By \Cref{lem:am-polars}, for every  $(\tau,z)\in \wti{\cS}^\circ$
\begin{equation}\label{eq:gk-tangent-kernel}
 T_z(\wti{\cS}^\circ)_\tau\subset \wti{K}_{\tau,z}
\end{equation}
and so $c\geq \ell$. 

Consider the projective bundle $\PP(\wti{\cW})\rar\wti{\cS}^\circ$ and the map
\[
 \Psi:\xymatrix@R=0in{
\PP(\wti{\cW})\ar[rr] &&  \PP(N^\vee_{\wti{X}/\HH_g})\\
			(\tau,z,[Q])\ar@{|->}[rr] && (\tau,[Q]).}
\]
For fixed $\tau$, let $x=\pi(\tau)$ and consider the open subset $\wti{\cS}^\circ_\tau$ of $\wti{\cS}'_\tau\subset A_\tau$. Since the automorphy factor of theta disappears after projectivization, the spaces $\PP(\wti{W}_{\tau,z})$ descend to an algebraic projective bundle $\PP(\cW)_{S^\circ_x}\rightarrow S^\circ_x$, where $S^\circ_x\subset\cS'_x$ is the image of $\wti{\cS}^\circ_\tau$ under $\CC^g\to A_\tau$, which is Zariski open in $\cS'_x$. Thus $\Psi$ restricts over $S^\circ_x$ to an algebraic map
\[
\Psi_x:\xymatrix@R=0in{
\PP(\cW)_{S^\circ_x}\ar[rr] && \PP(N^\vee_{X/\cA_g,x})\\
(z,[Q]) \ar@{|->}[rr] && [Q]
}
\]
Similarly to \Cref{lem:am-polars}, we claim that the general fiber of $\Psi_x$ is finite. Choose $x$ very general in the Hodge generic locus $X$, so that $A_x$ is simple. If a fiber $\Psi_x^{-1}([Q])$ were positive-dimensional, its projection to $A_x$ would contain an algebraic curve. At a general point of this curve its tangent line lies in $\wti{K}_{\tau,z}\subset\ker Q$, by \eqref{eq:gk-tangent-kernel} and \Cref{lem:g0-cubic-polars}. This contradicts \Cref{lem:simple} and proves the claim.

Since $\dim \wti{\cS}^\circ=\ell+\dim X$, the source of $\Psi$ has dimension $\ell+\dim X+(g-c)-1$. On a sufficiently small analytic open subset of $\PP(\wti{\cW})$ where $d\Psi$ is injective and $\Psi$ is an embedding, the image $Y$ of $\Psi$ therefore satisfies
\[
 \dim Y=\ell+\dim X+g-c-1.
\]
The projection $Y\to\wti{X}_{\reg}$ is then submersive and its fibers have dimension $\ell+g-c-1$, and its quadrics have corank at least $c$. Apply \Cref{mainthm:conormal} and \Cref{rmk:quadrics-c} to obtain
\begin{align*}
 \codim_{\cA_g}X &\geq \ell+g-c+\binom{c+1}{2} =g+\ell+\binom{c}{2}\\ &\geq g+\binom{\ell+1}{2} \geq g+\binom{k+1}{2},
\end{align*}
since $c\geq \ell\geq0$. This proves the theorem, except for the statement about $G_0$ without the Hodge genericity assumption, which we treat next.
\end{proof}

\subsection{Consequences for $G_0$ and $(\pa\theta)_{\null}$} 
The codimension estimate for $G_0$ holds without the Hodge genericity constraints: it is enough to exclude a product case.
\begin{proof}[Proof of the $G_0$ statement in \Cref{thm:gk-hodge}]
Suppose for a contradiction that $X$ is an irreducible component of $(\pa\theta)_{\null}$ or of $G_0$ such that $\codim_{\cA_g}X<g$ and that $X$ is not Hodge generic (otherwise we are already done), so that $X\subset S\subsetneq\cA_g$ for an irreducible proper special subvariety $S$. By \Cref{prop:large},
\[
 g-1\leq\codim_{\cA_g}S\leq \codim_{\cA_g}X<g.
\]
Consequently $\codim_{\cA_g}X=g-1$, $X=S$, and an irreducible component of $\wti{X}$ is an $\Sp_{2g}(\RR)$-translate of $\HH_1\times\HH_{g-1}$. At a general $\tau$, the induced linear change of coordinates gives a decomposition $E=\CC^g=E_1\oplus E_2$, with $\dim E_1=1$ and $\dim E_2=g-1$, such that
\[
 T_\tau\wti{X}=\Sym^2 E_1\oplus\Sym^2 E_2 \subset\Sym^2 E.
\]
Consequently every conormal quadric vanishes on both $E_1\times E_1$ and $E_2\times E_2$. Since at a general point $(\tau,z)$ of the family in \Cref{lem:g0-cubic-polars}, the cubic $C_{\tau,z}$ is nonzero, and all its polar quadrics are conormal to $\wti{X}$, \Cref{lem:g0-mixed-cubic} gives $C_{\tau,z}=0$, yielding a contradiction.

In the proof of \Cref{cor:odd-gradient-pure} below we will note that the locus $(\partial\theta)_{\null}\subset G_0$ is nonempty and has pure codimension $g$ for any $g\ge 3$.
\end{proof}

A direct consequence of the above estimate is that the vanishing theta gradient locus $(\partial\theta)_\null$ has pure codimension $g$ in $\cA_g$. This result was proven independently, by a different method not using Ax--Lindemann, by Hulek and the first named author in \cite{GH}, where it is also proven that all of its irreducible components are reduced (where the scheme structure is given by the vanishing of the coordinates of the theta gradient).

\begin{proof}[Proof of \Cref{cor:odd-gradient-pure}]
Working in $\HH_g$, the vanishing theta gradient locus for any fixed odd characteristic $m$ is locally defined by the $g$ holomorphic equations
\[
 \partial_{z_i}\theta_m(\tau,0)=0,  \qquad 1\leq i\leq g
\]
and so each of its irreducible components has codimension at most $g$ in
$\HH_g$; thus every irreducible component of $(\pa\theta)_\null$ has
codimension at most $g$ in $\cA_g$. Since $(\pa\theta)_\null\subset G_0$,
\Cref{thm:gk-hodge} shows that each such component has codimension at least
$g$, and hence exactly $g$.

Finally, we recall that $(\pa\theta)_\null$ is nonempty for any $g\geq3$, as it contains the locus of products of elliptic curves with a $(g-1)$-dimensional ppav with a vanishing even theta characteristic, see \cite{GSMHM}.
\end{proof}


\begin{thebibliography}{}

\bibitem{ACampo}
N.~A'Campo,
\emph{Tresses, monodromie et le groupe symplectique},
Comment. Math. Helv. \textbf{54} (1979), pp.~318--327.

\bibitem{AG}
M.~A.~Akivis and V.~V.~Goldberg,
\emph{Differential Geometry of Varieties with Degenerate Gauss Maps},
CMS Books in Mathematics \textbf{18}, Springer-Verlag, New York, 2004.

\bibitem{AM}
A.~Andreotti and A.~L.~Mayer,
\emph{On period relations for abelian integrals on algebraic curves}, 
Annali della Scuola Normale Superiore di Pisa - Scienze Fisiche e Matematiche, Serie 3, Vol.~{\bf{21}} (1967), pp.~189--238.

\bibitem{ACGH}
E.~Arbarello, M.~Cornalba, P.~A.~Griffiths and J.~Harris,
\emph{Geometry of Algebraic Curves, Volume I},
Grundlehren der mathematischen Wissenschaften \textbf{267},
Springer-Verlag, New York, 1985.

\bibitem{CT}
G.~Chenevier and O.~Ta\"{\i}bi,
\emph{Siegel modular forms of weight 13 and the Leech lattice},
Enseign. Math. {\bf{68}} (2022), no. 1/2, pp.~61--98.


\bibitem{CvG0}
C.~Ciliberto and G.~van der Geer, 
{\emph{The moduli space of abelian varieties and the singularities of the theta divisor}},
Surveys in Differential Geometry VII (Papers Dedicated to Atiyah, Bott, Hirzebruch, and Singer), International Press, 2002, pp.~61--81.

\bibitem{CvG}
C.~Ciliberto and G.~van der Geer,
\emph{Andreotti--Mayer loci and the Schottky problem},
Doc. Math. \textbf{13} (2008), pp.~453--504.

\bibitem{DSMS}
M.~Dittmann, R.~Salvati Manni and N.~Scheithauer,
\emph{Harmonic theta series and the Kodaira dimension of $\cA_6$},
Algebra and Number Theory \textbf{15}(1) (2021), pp.~271--285.

\bibitem{EL}
L.~Ein and R.~Lazarsfeld,
\emph{Singularities of Theta Divisors and the Birational Geometry of Irregular Varieties}, Journal of the American Mathematical Society {\bf{10}} (1997),
pp.~243--258.

\bibitem{GHclass}
S.~Grushevsky and K.~Hulek,
\emph{The class of the locus of intermediate Jacobians of cubic threefolds},
Invent. Math. \textbf{190} (2012), pp.~119--168.

\bibitem{GH}
S.~Grushevsky and K.~Hulek,
\emph{Boundaries of subvarieties of $\cA_g$, and vanishing theta gradient loci}, preprint arXiv:2612.xxxxx.

\bibitem{GIMS}
S.~Grushevsky, T.~Ibukiyama, G.~Mondello and R.~Salvati Manni,
\emph{Differentiating Siegel modular forms and the moving slope of \(\cA_g\)},
Int. Math. Res. Not. IMRN \textbf{2024}, no.~4, pp.~3442--3486.

\bibitem{GMSMT}
S.~Grushevsky, G.~Mondello, R.~Salvati Manni and J.~Tsimerman,
\emph{Compact subvarieties of the moduli space of complex abelian varieties},
preprint (2024), \href{https://arxiv.org/abs/2404.06009}{arXiv:2404.06009}.

\bibitem{GSMHM}
S.~Grushevsky and R.~Salvati Manni,
\emph{The loci of abelian varieties with points of high multiplicity
on the theta divisor},
Geom. Dedicata \textbf{139} (2009), pp.~233--247.

\bibitem{Kempf}
G.~Kempf,
\emph{On the geometry of a theorem of Riemann},
Ann. of Math. (2) \textbf{98} (1973), no.~1, pp.~178--185.

\bibitem{KUYAL}
B.~Klingler, E.~Ullmo and A.~Yafaev,
\emph{The hyperbolic Ax--Lindemann--Weierstrass conjecture},
Publ. Math. Inst. Hautes \'Etudes Sci. \textbf{123} (2016), pp.~333--360.

\bibitem{KUYsurvey}
B.~Klingler, E.~Ullmo and A.~Yafaev,
\emph{Bi-algebraic geometry and the Andr\'e--Oort conjecture},
in \emph{Algebraic Geometry: Salt Lake City 2015}, Part~2,
Proc. Sympos. Pure Math. \textbf{97.2}, AMS, 2018, pp.~319--359.

\bibitem{KMPS26}
T.~Kr\"amer, F.~Meng, M.~Popa and S.~Schreieder,
\emph{The generic vanishing conjecture and singularities of theta divisors},
preprint (2026), \href{https://arxiv.org/abs/2611.24361v3}{arXiv:2611.24361v3}.

\bibitem{MPT}
N.~Mok, J.~Pila and J.~Tsimerman,
\emph{Ax--Schanuel for Shimura varieties},
Ann. of Math. (2) \textbf{189} (2019), no.~3, pp.~945--978.

\bibitem{MSM}
G.~Mondello and R.~Salvati Manni,
\emph{Universally irreducible subvarieties of Siegel moduli spaces},
J. Reine Angew. Math. \textbf{806} (2024), pp.~37--70.

\bibitem{Mu}
D.~Mumford,
\emph{On the Kodaira dimension of the Siegel modular variety},
Proceedings of the Conference held in Ravello 1982, 
Lecture Notes in Mathematics \textbf{997} (1983), pp.~348--375.

\bibitem{Sat}
I.~Satake, \emph{Holomorphic imbeddings of symmetric domains into a Siegel space},
Amer. J. Math. \textbf{87} (1965), no.~2, pp.~425--461.

\bibitem{Tei87}
M.~Teixidor i Bigas,
\emph{Half-canonical series on algebraic curves},
Trans. Amer. Math. Soc. \textbf{302} (1987), no.~1, pp.~99--115.

\bibitem{Tei88}
M.~Teixidor i Bigas,
\emph{The divisor of curves with a vanishing theta-null},
Compos. Math. \textbf{66} (1988), no.~1, pp.~15--22.

\bibitem{U}
E.~Ullmo,
\emph{Applications du th\'eor\`eme d'Ax--Lindemann hyperbolique},
Compos. Math. \textbf{150} (2014), no.~2, pp.~175--190.

\bibitem{HW}
H.~Wang,
\emph{The Kodaira dimension and minimal models of $\cA_6$},
arXiv:2610.40136.

\bibitem{We}
 R.~Weissauer,
\emph{Untervarietäten der Siegelschen Modulmannigfaltigkeiten von allgemeinem Typ},
Math. Ann. \textbf{275} (1986), pp.~207--220.
\end{thebibliography}
\end{document}